\documentclass[12pt,titlepage]{amsart}
\usepackage{amsopn}
\usepackage{amssymb}
\usepackage{amsaddr}
\usepackage{graphicx}
\usepackage[all]{xy}
\usepackage{amscd}
\usepackage{color}
\usepackage[colorlinks]{hyperref}
\usepackage{amsmath,amsthm,amsfonts,amssymb}
\usepackage{verbatim}
\usepackage{latexsym}

\newtheorem{theorem}{Theorem}[section]
\newtheorem{lemma}[theorem]{Lemma}
\newtheorem{proposition}[theorem]{Proposition}

\newtheorem{example}[theorem]{Example}

\newtheorem{remark}[theorem]{Remark}

\newtheorem{thm}{Theorem}[section]

 \newtheorem{conj}[thm]{Conjecture}
 \theoremstyle{definition}
 \theoremstyle{remark}
 \newtheorem{fact}[theorem]{Fact}

\newcommand{\C}{\mathbb{C}}
\newcommand{\D}{\mathbb{D}}
\newcommand{\T}{\mathbb{T}}
\newcommand{\Z}{\mathbb{Z}}
\newcommand{\B}{\mathcal{B}}
\newcommand{\A}{\mathcal{A}}

\newcommand{\WOT}{\mathrm{WOT}}
\newcommand{\spanwot}{\overline{\operatorname{span}}^{\,\WOT}}
\newcommand{\ip}[2]{\langle #1,#2\rangle}

\begin{document}
\title[Remarks on a conjecture on frame representations]
{Remarks on a conjecture of Bailey, Han, Kornelson, Larson, and
Liu on frame representations of commutative semigroups}

\author{Jahangir Cheshmavar}
\author[J. Cheshmavar]{}

\email{j$_{_-}$cheshmavar@pnu.ac.ir}
\address{Department of Mathematics,
Payame Noor University, P.O.Box: 19395-4697, Tehran, Iran \\
\emph{j$_{_-}$cheshmavar@pnu.ac.ir}\\
}


 \dedicatory{} \commby{}
\begin{abstract}
Bailey, Han, Kornelson, Larson and Liu conjectured that for every
unital commutative semigroup $S$, the WOT-closed algebra generated
by any frame representation of $S$ is maximal abelian. We prove
that, for left cancellative $S$, it is equivalent to the statement
that the WOT-closed algebra generated by the compression of the
left regular representation to any co-invariant subspace is
maximal abelian. We show that the natural candidates for
counterexamples, namely multiplicity-m shifts and diagonal
matrices with repeated eigenvalues, generate non-maximal-abelian
algebras but admit no frame vector. We also verify the conjecture
in finite dimensions and, by a short argument based on the
theorems of Beurling and Sarason, for $S=\Z_+$, and we give a
Parseval frame representation of $Z_+^2$ on the Bergman space for
which the conjecture holds. Finally, we conclude this note by
raising several questions connecting operator algebra and frame
theory.
\end{abstract}
\maketitle

\maketitle

\section{\textbf{Introduction}}

Throughout, $S$ is a countable unital semigroup with identity $e$,
and all Hilbert spaces are separable and nonzero. A
\emph{representation} of $S$ on $H$ is a semigroup homomorphism
$\pi:S\to B(H)$ with $\pi(e)=I$. It is a \emph{frame
representation} if there is a \emph{single} vector $\xi\in H$ such
that $\{\pi(s)\xi\}_{s\in S}$ is a frame for $H$; such a $\xi$ is
a \emph{frame vector}. In particular, a frame representation
admits a cyclic vector for the algebra it generates. We write
\begin{eqnarray} \label{eqn:algebra}
\A_\pi:=\spanwot\{\pi(s):s\in S\},
\end{eqnarray}
and $\mathcal
G'=\{T\in B(H):TA=AT\ , \forall A\in\mathcal G\}$ for the
commutant of $\mathcal G\subseteq B(H)$. An abelian algebra $\A$
is \emph{maximal abelian} if $\A=\A'$.

Bailey et al. \cite{BHKLL} characterized the \emph{central} frame
representations, those all of whose frame vectors are equivalent,
by co-hyperinvariance of the range of the analysis operator with
respect to the left regular representation. They proved that every
frame representation of $\Z_+^k$ is central, extending the case
$k=1$ of Christensen et al. \cite{CHP}, and they proposed the
following conjecture:

\begin{conj} [Bailey, Han, Kornelson, Larson and Liu,
\cite{BHKLL}] \label{conj} Let $S$ be a unital commutative
semigroup (with or without the cancellation property). Then for
every frame representation $\pi:S \rightarrow B(H)$, the
WOT-closed algebra $\A_\pi$ defined in (\ref{eqn:algebra}) is
maximal abelian.
\end{conj}

Since $S$ is commutative, $\A_\pi\subseteq\A_\pi'$ always, so the
content of the conjecture is the inclusion
$\A_\pi'\subseteq\A_\pi$. The question is open for $S=\Z_+^k$ with
$k\ge2$; the case $k=1$ is treated in Section~\ref{sec:Z}.

\begin{remark}\label{rem:background}
A WOT-closed unital self-adjoint abelian algebra with a cyclic
vector is maximal abelian \cite{KR}. This fails for
non-self-adjoint algebras, even for algebras generated by
$\{A^n:n\ge0\}$ for a single $A\in B(H)$ (see \cite{DGH} and the
discussion in \cite{BHKLL}). A frame representation is a much
stronger requirement than a cyclic vector, since the orbit must
satisfy the two-sided frame inequality. The conjecture asks
whether this stronger condition forces maximal abelianness. It
thus connects frame theory with the maximality of non-self-adjoint
operator algebras generated by commuting operators. For $S=\Z_+$
the conjecture does hold, because Beurling's theory gives an
explicit description of the algebra (Section~\ref{sec:Z}).
\end{remark}

\begin{proposition}\label{prop:findim}
If $\dim H<\infty$ and $S$ is commutative, then $\A_\pi$ is
maximal abelian for every frame representation $\pi$ of $S$ on
$H$.
\end{proposition}

\begin{proof}
Let $\xi$ be a frame vector, so
$\operatorname{span}\{\pi(s)\xi\}=H$ and hence $\A_\pi\xi=H$. Let
$T\in\A_\pi'$ and choose $A\in\A_\pi$ with $A\xi=T\xi$. For every
$B\in\A_\pi$, using that $T$ commutes with $B$ and that $\A_\pi$
is abelian, $TB\xi=BT\xi=BA\xi=AB\xi$. Thus $T=A$ on
$\A_\pi\xi=H$, so $T=A\in\A_\pi$.
\end{proof}

The conjecture is therefore a question about infinite-dimensional
spaces. The remaining sections are organized as follows.
Section~\ref{sec:prelim} collects the classical facts used later,
and shows that multiplicity yields non-maximal-abelian algebras
without frame vectors. Section~\ref{sec:compr} reformulates the
conjecture in terms of compressions of the left regular
representation. Section~\ref{sec:Z} verifies the conjecture for
$\Z_+$, and gives an example for $\Z_+^2$ along with a list of
open questions.

\section{\textbf{Classical facts and non-maximal-abelian algebras}}\label{sec:prelim}

We collect the standard results used in Section~\ref{sec:Z}. None
of them are new, and each is stated, citing sources.

Let $H^2=H^2(\D)$ be the Hardy space, $T=M_z$ the unilateral shift
on it, and $H^\infty=H^\infty(\D)$ the algebra of bounded analytic
functions with the supremum norm. Every $f\in H^2$ has a
nontangential boundary function in $L^2(\T)$ (Fatou), the map
$f\mapsto f|_{\T}$ identifies $H^2$ isometrically with a closed
subspace of $L^2(\T)$, and for $\varphi\in H^\infty$ the boundary
function satisfies $\|\varphi|_\T\|_{L^\infty}=\sup_{\D}|\varphi|$
and $\|M_\varphi\|=\|\varphi\|_\infty$ (see, e.g.,
\cite{Rudin,Duren}). A closed subspace $N\subseteq H^2$ is
\emph{invariant} if $TN\subseteq N$, and $M\subseteq H^2$ is
\emph{co-invariant} if $M^\perp$ is invariant. By Fatou's theorem
\cite{Duren}, every $\theta\in H^\infty(\mathbb D)$ has a radial
limit $\theta(e^{i\alpha})=\lim_{r\to1^-}\theta(re^{i\alpha})$ for
almost every $\alpha$, and $\theta$ is called an \emph{inner
function} if $|\theta(e^{i\alpha})|=1$ almost everywhere on
$\mathbb T$.

\begin{fact}\label{fact:beurling}
Let $N\neq\{0\}$ be a closed $T$-invariant subspace of $H^2$. Then
$N=\theta H^2$ for an inner function $\theta$, unique up to a
unimodular constant factor. Consequently, a nonzero co-invariant
subspace $M\subseteq H^2$ is either $M=H^2$ (the case
$M^\perp=\{0\}$) or
\[
M=K_\theta:=H^2\ominus\theta H^2
\]
with $\theta$ a \emph{nonconstant} inner function (a constant
$\theta$ would give $M=\{0\}$).
\end{fact}
{\textit{Proof of the fact \ref{fact:beurling}.}} This is the
original theorem of Beurling \cite{Beurling}, see also,
\cite{Duren,Nikolski}. The subspaces $K_\theta$ are the
\emph{model spaces}.

\begin{fact}\label{fact:sarason}
For a nonconstant inner function $\theta$ let $P_\theta$ be the
orthogonal projection of $H^2$ onto $K_\theta$ and let
$S_\theta:=P_\theta T|_{K_\theta}$ (the \emph{compressed shift}).
For $\varphi\in H^\infty$ the operator $M_\varphi$ leaves $\theta
H^2$ invariant, so
\[
\varphi(S_\theta):=P_\theta M_\varphi|_{K_\theta},
\]
is well defined, and $\varphi\mapsto\varphi(S_\theta)$ is a
contractive algebra homomorphism extending the polynomial
functional calculus. Then the following statements hold:
\begin{enumerate}
\item[(a)] $\{T\}'=\{M_\varphi:\varphi\in H^\infty\}$. \item[(b)]
$\{S_\theta\}'=\{\varphi(S_\theta):\varphi\in H^\infty\}$;
moreover each $X\in\{S_\theta\}'$ can be written
$X=\varphi(S_\theta)$ with $\|\varphi\|_\infty=\|X\|$.
\end{enumerate}
\end{fact}
{\textit{Proof of the fact \ref{fact:sarason}.}} Part~(a) is
classical (it follows, for instance, from the argument used for
Fact~\ref{fact:kernel} below, with the Hardy kernel). Part~(b) is
Sarason's theorem \cite{Sarason}; it is the first instance of the
commutant lifting theorem, whose general form is due to Sz.-Nagy
and Foia\c{s} (see, e.g., \cite{SzNFBK,Nikolski}). The
homomorphism property of $\varphi\mapsto\varphi(S_\theta)$ follows
from $P_\theta M_\varphi=P_\theta M_\varphi P_\theta$, which
holds, because $\theta H^2$ is invariant under $M_{\varphi}$,
i.e., $P_{\theta}M_{\varphi}(I-P_{\theta})=0$.

\begin{fact}\label{fact:fejer}
For $\varphi\in L^1(\T)$ with Fourier series
$\sum_{k\in\Z}\hat\varphi(k)e^{ik t}$, let $s_k\varphi$ be the
symmetric partial sums and let
\[
\sigma_n\varphi:=\frac1{n+1}\sum_{k=0}^{n}s_k\varphi=F_n*\varphi,
\]
be the Fej\'er means, where $F_n\ge0$ is the Fej\'er kernel and
$\frac1{2\pi}\int F_n=1$. Then the following statements hold:
\begin{enumerate}
\item[(a)]
$\|\sigma_n\varphi\|_{L^\infty}\le\|\varphi\|_{L^\infty}$ (because
$F_n\ge0$ has integral one). \item[(b)] (Fej\'er-Lebesgue)
$\sigma_n\varphi\to\varphi$ almost everywhere on $\T$ (indeed at
every Lebesgue point of $\varphi$).
\end{enumerate}
If $\varphi\in H^\infty$, then $\hat\varphi(k)=0$ for $k<0$, and
$\sigma_n\varphi$ is the polynomial
$\sum_{k=0}^n\bigl(1-\frac{k}{n+1}\bigr)\hat\varphi(k)z^k$ in $z$;
by the maximum principle its supremum over $\D$ equals its
supremum over $\T$, hence is at most $\|\varphi\|_\infty$.
\end{fact}
{\textit{Proof of the fact \ref{fact:fejer}.}} See
\cite{Katznelson,Zygmund}.

\begin{fact}\label{fact:pointwise}
If $\varphi\in H^\infty$ and $\varphi(z)=\sum_k a_kz^k$, then for
every $z\in\D$ we have $\sigma_n\varphi(z)\to\varphi(z)$ as
$n\to\infty$.
\end{fact}
{\textit{Proof of the fact \ref{fact:pointwise}.}} For fixed
$z\in\D$ the Taylor series converges, and $\sigma_n\varphi(z)$ is
the Ces\`aro mean of its partial sums. Ces\`aro summation is
regular, i.e.\ it preserves the sum of a convergent series
\cite{Hardy}. No Fej\'er kernel is needed for this statement.

\begin{fact} \label{fact:kernel}
Let $A^2(\D)$ be the Bergman space of analytic functions on $\D$
that are square integrable for normalized area measure $dA$. Then
$\|z^n\|^2=\frac1{n+1}$, and point evaluations are bounded, with
reproducing kernel
\[
K_w(z)=\sum_{n\ge0}(n+1)\,\overline w^{\,n}z^n=(1-\overline
wz)^{-2},\qquad f(w)=\ip{f}{K_w}.
\]
For every bounded analytic $\varphi$ one has
$M_\varphi^*K_w=\overline{\varphi(w)}K_w$. Moreover, for each
$w\in\D$,
\[
\ker(M_z^*-\overline w)=\C K_w .
\]
\end{fact}
{\textit{Proof of the fact \ref{fact:kernel}.}} For the kernel and
basic properties see \cite{Zhu,HKZ,DS}; for reproducing kernel
Hilbert spaces in general see \cite{PR}. The identity
$M_\varphi^*K_w=\overline{\varphi(w)}K_w$ follows from
$\ip{f}{M_\varphi^*K_w}=\ip{\varphi
f}{K_w}=\varphi(w)f(w)=\ip{f}{\overline{\varphi(w)}K_w}$. The
statement about the kernel of $M_z^*-\overline w$ follows from
$$\ker(M_z^*-\overline w)=(\operatorname{ran}(M_z-w))^\perp,$$ and
$$\operatorname{ran}(M_z-w)=\{h\in A^2(\D):h(w)=0\}=K_w^\perp.$$ The
second equality holds because if $h(w)=0$ then $h/(z-w)$ is
analytic, bounded near $w$, and bounded by $|h|/\delta$ on
$\{|z-w|\ge\delta\}$, hence lies in $A^2(\D)$. The Hardy-space
analogue (with $K_w$ replaced by $(1-\overline wz)^{-1}$) gives
Fact~\ref{fact:sarason}(a) by the same argument as in
Example~\ref{ex:bergman} below.\\

Now we show that multiplicity yields non-maximal-abelian algebras
without frame vectors.
\begin{example}\label{ex:diag}
Let $A=\operatorname{diag}(1,1,2)$ on $\C^3$ and $\pi(n)=A^n$.
Then
$\A_\pi=\{\operatorname{diag}(\alpha,\alpha,\beta):\alpha,\beta\in\C\}$
and
\[
\A_\pi'=\left\{\begin{pmatrix}X&0\\0&t\end{pmatrix}:X\in M_2(\C),\
t\in\C\right\}\supsetneq\A_\pi .
\]
For $\xi=(a,b,c)$ we have $A^n\xi=(a,b,0)+2^n(0,0,c)$, which lies
in a subspace of dimension at most $2$. So $\pi$ has no cyclic
vector, hence no frame vector, and it is not a counterexample. By
contrast, $A=\operatorname{diag}(1,2,3)$ with $\xi=(1,1,1)$ gives
a frame representation (the Vandermonde matrix on the nodes
$1,2,3$ is invertible), and $\A_\pi$ is the algebra of all
diagonal matrices, which is maximal abelian.
\end{example}

\begin{proposition}\label{prop:mult}
Let $m\ge2$, let $T$ be the unilateral shift on $H^2(\D)$, and let
$$V=T\otimes I_m \,\ \mbox{on}\,\ H=H^2(\D)\otimes\C^m.$$ Define $\pi(n)=V^n$
for $n\in\Z_+$. Then the following statements hold:
\begin{enumerate}
\item[(i)] $\A_\pi$ is not maximal abelian; \item[(ii)] no $\xi\in
H$ has $\{V^n\xi\}_{n\ge0}$ complete in $H$. In particular $\pi$
is not a frame representation.
\end{enumerate}
\end{proposition}

\begin{proof}
For (i), the algebra $\{A\otimes I_m:A\in B(H^2(\D))\}$ is
WOT-closed and contains each $V^n$, so $\A_\pi\subseteq\{A\otimes
I_m\}$. Let $R\in M_m(\C)$ be non-scalar (for $m=2$, the swap).
Then $I\otimes R$ commutes with every $T^n\otimes I_m$, hence lies
in $\A_\pi'$, but it is not of the form $A\otimes I_m$. Thus
$\A_\pi\subsetneq\A_\pi'$.

For (ii), suppose $\operatorname{span}\{V^n\xi\}$ is dense in $H$.
Since $V$ is an isometry, $VH$ is closed, so $\C\xi+VH$ is closed.
It contains $\xi$, and $V^n\xi=V(V^{n-1}\xi)\in VH$ for $n\ge1$;
hence it contains $\operatorname{span}\{V^n\xi\}$ and therefore
equals $H$. Consequently $\dim(H\ominus VH)\le1$. But $$H\ominus
VH=\ker V^*=(\ker T^*)\otimes\C^m,$$ has dimension $m\ge2$, a
contradiction.
\end{proof}

\section{\textbf{Reformulation via compressions}}\label{sec:compr}

In this section $S$ is countable, unital, commutative and has the
left cancellation property in the sense that, for every $s,t$, and
$z \in \mathcal S$, whenever $st=sz$ we have $t=z$. Then each
$\lambda(s)$, defined by $\lambda(s)\delta_t=\delta_{st}$ on
$\ell^2(S)$, is an isometry. Recall that a closed subspace
$M\subseteq\ell^2(S)$ is co-invariant if $M^\perp$ is invariant
under every $\lambda(s)$.

With $P$ the orthogonal projection onto $M$, this is equivalent to
$P\lambda(s)=P\lambda(s)P$ for all $s$. Put
\[
\lambda_P(s):=P\lambda(s)|_M\in B(M),\qquad
\B_P:=\spanwot\{\lambda_P(s):s\in S\}\subseteq B(M).
\]

\begin{lemma}\label{lem:modelrep}
Let $M\neq\{0\}$ be co-invariant. Then $\lambda_P$ is a
representation of $S$ on $M$, and $P\delta_e$ is a Parseval frame
vector for it whose analysis operator is the inclusion
$M\hookrightarrow\ell^2(S)$. In particular, the range of this
analysis operator is $M$ itself.
\end{lemma}

\begin{proof}
Using $P\lambda(s)=P\lambda(s)P$ we get
$$\lambda_P(s)\lambda_P(t)=P\lambda(s)P\lambda(t)|_M=P\lambda(s)\lambda(t)|_M=\lambda_P(st),$$
and $\lambda_P(e)=I_M$. Also
$\lambda_P(s)P\delta_e=P\lambda(s)P\delta_e=P\lambda(s)\delta_e=P\delta_s$.
For $f\in M$, $$\ip{f}{P\delta_s}=\ip{f}{\delta_s},$$ so
\[
\sum_s|\ip{f}{P\delta_s}|^2=\sum_s|\ip{f}{\delta_s}|^2=\|f\|^2,
\]
and the analysis operator is $f\mapsto(\ip f{\delta_s})_s=f$.
\end{proof}

\begin{lemma}\label{lem:model}
Let $\pi$ be a frame representation of $S$ with frame vector
$\xi$. Let $$\Theta=\Theta_\xi:H\to\ell^2(S),$$ be its analysis
operator, $M=\Theta(H)$, and $P$ the orthogonal projection onto
$M$. Then $M$ is co-invariant, $W:=\Theta^*|_M:M\to H$ is
invertible, and
\[
\pi(s)=W\lambda_P(s)W^{-1}\qquad(s\in S).
\]
\end{lemma}

\begin{proof}
By left cancellation, $\lambda(s)^*\delta_t=\delta_w$ if $t=sw$
(and $w$ is then unique), and $\lambda(s)^*\delta_t=0$ if $t\notin
sS$. Hence, for $x\in H$,
\begin{eqnarray*}
\lambda(s)^*\Theta
x&=&\sum_{t}\ip{x}{\pi(t)\xi}\lambda(s)^*\delta_t=\sum_{w}\ip{x}{\pi(sw)\xi}\delta_w\\
&=&\sum_w\ip{\pi(s)^*x}{\pi(w)\xi}\delta_w=\Theta\pi(s)^*x .
\end{eqnarray*}
So $M$ is invariant under every $\lambda(s)^*$, i.e.\ co-invariant
(this is \cite[Proposition~1(i)]{BHKLL}). Taking adjoints gives
$\pi(s)\Theta^*=\Theta^*\lambda(s)$.

Since $\Theta$ is bounded below, $M$ is closed and
$\Theta^*\Theta$ is invertible, so $\Theta^*$ maps $\ell^2(S)$
onto $H$. Moreover $\ker\Theta^*=M^\perp$. Hence $\Theta^*$ is
injective on $M$, and it maps $M$ onto $H$ because,
$$\Theta^*(\ell^2(S))=\Theta^*(M\oplus M^\perp)=\Theta^*M.$$ By the
open mapping theorem, $W$ is invertible. For $u\in M$, we have
\[
\pi(s)Wu=\Theta^*\lambda(s)u=\Theta^*P\lambda(s)u+\Theta^*(I-P)\lambda(s)u=W\lambda_P(s)u,
\]
because $\Theta^*$ vanishes on $M^\perp$.
\end{proof}

\begin{proposition}\label{prop:equiv}
Let $S$ be countable, unital, commutative and left cancellative.
\begin{enumerate}
\item[(a)] Let $\pi$ be a frame representation with frame vector
$\xi$, $M=\Theta_\xi(H)$ and $P$ the projection onto $M$. Then
$\A_\pi$ is maximal abelian in $B(H)$ if and only if $\B_P$ is
maximal abelian in $B(M)$. \item[(b)] The following are
equivalent:
\begin{enumerate}
\item[(i)] $\A_\pi$ is maximal abelian for every frame
representation $\pi$ of $S$; \item[(ii)] $\B_P$ is maximal abelian
for every nonzero co-invariant subspace $M\subseteq\ell^2(S)$.
\end{enumerate}
\end{enumerate}
In particular, conjecture (\ref{conj}) holds for $S$ if and only
if (ii) holds.
\end{proposition}

\begin{proof}
(a) Define $\Phi:B(H)\to B(M)$ by $\Phi(X)=W^{-1}XW$. It is an
algebra isomorphism and a WOT-homeomorphism, since
$$\ip{W^{-1}XWu}{v}=\ip{X(Wu)}{(W^{-1})^*v},$$ and the inverse has
the same form. By Lemma~\ref{lem:model},
$\Phi(\pi(s))=\lambda_P(s)$. A linear WOT-homeomorphism carries
WOT-closed linear spans onto WOT-closed linear spans, so
$\Phi(\A_\pi)=\B_P$. An algebra isomorphism of the full operator
algebras satisfies $\Phi(\mathcal G')=\Phi(\mathcal G)'$. Hence
$\A_\pi=\A_\pi'$ if and only if $\B_P=\B_P'$.

(b) (ii)$\Rightarrow$(i): given a frame representation $\pi$, the
space $M=\Theta_\xi(H)$ is nonzero and co-invariant by
Lemma~\ref{lem:model}, so (a) applies.

(i)$\Rightarrow$(ii): for nonzero co-invariant $M$,
Lemma~\ref{lem:modelrep} shows that $\lambda_P$ is a frame
representation of $S$ on $M$, and by definition
$\A_{\lambda_P}=\B_P$. So (i) gives that $\B_P$ is maximal
abelian.
\end{proof}

\begin{remark}
No centrality, co-hyperinvariance or maximal abelianness of the
algebra generated by the left regular representation is used. The
compression map $X\mapsto PX|_M$ is WOT-continuous and
multiplicative on that algebra and maps it into $\B_P$. Continuity
alone does not give that its image is WOT-closed, so the
statements are formulated in terms of $\B_P$ itself.
\end{remark}

\begin{remark}\label{rem:8}
If $\xi$ is a frame vector for $\pi$ and $T\in\A_\pi'$, then
$T\pi(s)\xi=\pi(s)T\xi$, so $T$ is determined by the vector
$T\xi$. Thus $\A_\pi'$ embeds into $H$ via $T\mapsto T\xi$, and
the conjecture says that every such $T$ is a WOT-limit of linear
combinations of the $\pi(s)$.
\end{remark}

\section{\textbf{The case $S=\Z_+$}}\label{sec:Z}

The following is a short argument based on classical theorems
(Section~\ref{sec:prelim}).


\begin{proposition}\label{prop:Z}
For $S=\Z_+$, $\A_\pi$ is maximal abelian for every frame
representation $\pi$.
\end{proposition}

\begin{proof}
By Proposition~\ref{prop:equiv} it suffices to show that $\B_P$ is
maximal abelian for every nonzero co-invariant
$M\subseteq\ell^2(\Z_+)$. Identify $\ell^2(\Z_+)$ with $H^2(\D)$
via $\delta_n\leftrightarrow z^n$, so that $\lambda(1)=T$. By
Fact~\ref{fact:beurling}, $M=H^2$ or $M=K_\theta$ with $\theta$ a
nonconstant inner function. Put $S_\theta:=PT|_M$, where
$S_\theta=T$ if $M=H^2$. Since $\Z_+$ is generated by $1$, $\B_P$
is the WOT-closed algebra generated by $S_\theta$, and
$\B_P'=\{S_\theta\}'$.

By co-invariance, $PM_z=PM_zP$, so $PM_{z^k}|_M=S_\theta^k$ for
all $k\ge0$; hence for a polynomial $p$ we have
$PM_p|_M=p(S_\theta)$, which agrees with $\varphi(S_\theta)$ of
Fact~\ref{fact:sarason} when $\varphi=p$ (and with $M_p$ when
$M=H^2$).

Now we show that $\varphi(S_\theta)\in\B_P$ for every $\varphi\in
H^\infty$. Let $\sigma_n\varphi$ be the Fej\'er means of
$\varphi$. They are polynomials,
$\|\sigma_n\varphi\|_\infty\le\|\varphi\|_\infty$ and
$\sigma_n\varphi\to\varphi$ almost everywhere on $\T$
(Fact~\ref{fact:fejer}). For $f\in M\subseteq H^2$, the functions
$|\sigma_n\varphi\cdot f-\varphi f|^2$ on $\T$ converge to $0$
a.e.\ and are dominated by $4\|\varphi\|_\infty^2|f|^2\in
L^1(\T)$, so $\sigma_n\varphi\cdot f\to\varphi f$ in $H^2$. Hence
\[
\|(\sigma_n\varphi)(S_\theta)f-\varphi(S_\theta)f\|\le\|(\sigma_n\varphi-\varphi)f\|_{H^2}\to0
.
\]
Thus $(\sigma_n\varphi)(S_\theta)\to\varphi(S_\theta)$ in the
strong operator topology, hence in WOT. Since
$(\sigma_n\varphi)(S_\theta)=p_n(S_\theta)\in\B_P$ for the
polynomials $p_n=\sigma_n\varphi$, we get
$\varphi(S_\theta)\in\B_P$.

Also, by Fact~\ref{fact:sarason},
$\{S_\theta\}'=\{\varphi(S_\theta):\varphi\in H^\infty\}$ (part
(a) if $M=H^2$, part (b) if $M=K_\theta$).

Therefore, using the points above,
\[
\B_P'=\{S_\theta\}'\subseteq\B_P\subseteq\B_P',
\]
where the last inclusion holds because $\B_P$ is abelian. So
$\B_P=\B_P'$.
\end{proof}

The following example provides a Parseval frame representation of
$\Z_+^2$ on the Bergman space.

\begin{example}\label{ex:bergman}
Let $A^2(\D)$ be the Bergman space with normalized area measure,
with reproducing kernel $K_w(z)=(1-\overline wz)^{-2}$
(Fact~\ref{fact:kernel}), and let $M_z$ denote multiplication by
$z$. Define
\[
\pi:\Z_+^2\to B(A^2(\D)),\qquad \pi(a,b)=M_z^{\,a+b},\qquad \xi=1
.
\]
This is a representation, since $(a,b)\mapsto a+b$ is a semigroup
homomorphism. The orbit $\{\pi(a,b)\xi\}=\{z^{a+b}\}_{a,b\ge0}$
contains $z^n$ exactly $n+1$ times. For $f=\sum_nc_nz^n\in
A^2(\D)$, we have $$\ip{f}{z^n}=c_n\|z^n\|^2=c_n/(n+1),$$ so
\begin{eqnarray*}
\sum_{a,b\ge0}|\ip{f}{z^{a+b}}|^2&=&\sum_{n\ge0}(n+1)\,\frac{|c_n|^2}{(n+1)^2}\\
&=&\sum_{n\ge0}\frac{|c_n|^2}{n+1}=\|f\|^2.
\end{eqnarray*}
Hence $\pi$ is a Parseval frame representation of $\Z_+^2$ with
frame vector $1$. Its algebra $\A_\pi$ is the WOT-closed algebra
generated by $M_z$.

\smallskip
We show that $\A_\pi$ is maximal abelian. First,
$M_\varphi\in\A_\pi$ for every $\varphi\in H^\infty$. Indeed, the
Fej\'er means $\sigma_n\varphi$ are polynomials with
$\sup_{\D}|\sigma_n\varphi|\le\|\varphi\|_\infty$ and
$\sigma_n\varphi\to\varphi$ pointwise on $\D$
(Facts~\ref{fact:fejer} and~\ref{fact:pointwise}). For $f\in
A^2(\D)$, $|\sigma_n\varphi-\varphi|^2|f|^2\to0$ pointwise and is
dominated by $4\|\varphi\|_\infty^2|f|^2\in L^1(dA)$, so
$M_{\sigma_n\varphi}f\to M_\varphi f$ in norm. Thus
$M_{\sigma_n\varphi}\to M_\varphi$ strongly, hence in WOT, and
$M_\varphi\in\A_\pi$.

Conversely, let $X\in\A_\pi'$, so $X$ commutes with $M_z$, and put
$g=X1$. By Fact~\ref{fact:kernel}, $$\ker(M_z^*-\overline w)=\C
K_w.$$ Since $$M_z^*X^*K_w=X^*M_z^*K_w=\overline w\,X^*K_w,$$ we
get $X^*K_w=c(w)K_w$ for some scalar $c(w)$. Pairing with $1$ and
using $\ip{K_w}{1}=1$ gives
$$c(w)=\ip{X^*K_w}{1}=\ip{K_w}{X1}=\overline{g(w)}.$$ Therefore
\[
(Xf)(w)=\ip{Xf}{K_w}=\ip{f}{X^*K_w}=g(w)f(w)\qquad(f\in A^2(\D),\
w\in\D),
\]
so $X=M_g$. Moreover $\|X^*K_w\|=|g(w)|\,\|K_w\|$ and
$\|X^*K_w\|\le\|X\|\|K_w\|$, so $|g(w)|\le\|X\|$ for every $w$;
thus $g\in H^\infty$ and $X=M_g\in\A_\pi$ by the first part. So
$\A_\pi'\subseteq\A_\pi$, in agreement with the conjecture.
\end{example}

\begin{remark}
This representation is the model-space representation of $\Z_+^2$
attached to the co-invariant subspace
$M=\overline{\operatorname{span}}\{k_{(w,w)}:w\in\D\}\subseteq
H^2(\D^2)\cong\ell^2(\Z_+^2)$, where
$k_{u}(z)=\prod_{i=1}^2(1-\overline{u_i}z_i)^{-1}$ is the
reproducing kernel of $H^2(\D^2)$. Indeed, $$M^\perp=\{f:f(w,w)=0\
\forall w\in\D\},$$ is invariant under both shifts, and
$$S_i^*k_{(w,w)}=M_{z_i}^*k_{(w,w)}=\overline w\,k_{(w,w)},$$ for
$i=1,2$ (with $S_i=PM_{z_i}|_M$), so the compressed shifts
coincide, i.e., $S_1=S_2$. The map $f\mapsto f(z,z)$ sends
$k_{(w,w)}$ to $K_w$, and the Gram matrices agree, because
$$\ip{k_{(w,w)}}{k_{(v,v)}}=k_{(w,w)}(v,v)=(1-\overline
wv)^{-2}=\ip{K_w}{K_v}.$$ So it extends to a unitary from $M$ onto
$A^2(\D)$ carrying $S_1=S_2$ to $M_z$ and $P\delta_e=k_{(0,0)}=1$
to $1$. We include the example as an illustration only. Since
$\pi$ factors through the homomorphism $(a,b)\mapsto a+b$, it
provides no evidence about quotient modules in which $S_1$ and
$S_2$ are genuinely different.
\end{remark}

We conclude this note by raising the following questions:

\bigskip

\textbf{$Q_1$}. Let $k\ge2$, let $M\neq\{0\}$ be a quotient module
of $H^2(\D^k)$, i.e.\ a closed subspace whose orthogonal
complement is invariant under $M_{z_1},\dots,M_{z_k}$, let $P$ be
the orthogonal projection onto $M$, and put $S_i=PM_{z_i}|_M$ for
$i=1,\dots,k$. Is every operator in $B(M)$ that commutes with
$S_1,\dots,S_k$ a WOT-limit of linear combinations of the
monomials $S_1^{n_1}\cdots S_k^{n_k}$? Equivalently, is the
WOT-closed algebra $\mathcal B_P$ generated by $S_1,\dots,S_k$
maximal abelian? By Proposition~3.3, an affirmative answer for
every such $M$ is equivalent to Conjecture~\ref{conj} for
$\Z_+^k$.

\begin{remark}
\begin{enumerate}
\item[(i)] Co-invariance gives $P M_{z_i} = P M_{z_i} P$, so
$S_1,\cdots,S_k$ commute and $P M_{z^n}|_M = S_1^{n_1} \cdots
S_k^{n_k}$. Hence $B_P$ is exactly the WOT-closed span of these
monomials, and it is abelian.

\item[(ii)] For $k = 1$ the answer is yes (Prop.~\ref{prop:Z}).
For $k = 2$ the diagonal quotient of Example~\ref{ex:bergman} also
gives yes, but only because $S_1 = S_2$ there.

\item[(ii)] The vector $P\delta_e$ is cyclic for $B_P$, so a
counterexample is a quotient module M and an operator $X$ in
$\{S_1,\cdots,S_k\}'$ that is not a WOT-limit of polynomials in
$S_1,\cdots,S_k$. By Remark~\ref{rem:8}, such an $X$ is determined
by the single vector $X(P\delta_e) \in M$.
\end{enumerate}
\end{remark}

\textbf{$Q_2$}. Does Proposition~\ref{prop:equiv} extend to
commutative semigroups without cancellation, for which
$\lambda(s)$ need not even be bounded, let alone an isometry? Is
there a counterexample to conjecture (\ref{conj}) among them? A
frame representation of a finite semigroup acts on a
finite-dimensional space (the orbit is a finite set), so by
Proposition~\ref{prop:findim} a counterexample must have $S$
infinite.
\section*{\textbf{Acknowledgment}}
The author acknowledge the use of generative AI for assistance in
reviewing and improving this manuscript

\section*{\textbf{Statements and Declarations}}

\noindent\textbf{Conflict of interest:} The author declares that there are no conflicts of interest.\\
\textbf{Data availability:} No datasets were generated or analyzed during the current study.\\
\textbf{Funding:} The author declares that no funds, grants, or
other support were received during the preparation of this
manuscript.


\begin{thebibliography}{99}

\bibitem{BHKLL}
V.~Bailey, D.~Han, K.~Kornelson, D.~Larson and R.~Liu,
\emph{Dynamical frames and hyperinvariant subspaces}, Appl.\
Comput.\ Harmon.\ Anal.\ \textbf{81} (2026), 101824.

\bibitem{Beurling}
A.~Beurling, \emph{On two problems concerning linear
transformations in Hilbert space}, Acta Math.\ \textbf{81} (1949),
239-255.

\bibitem{CHP}
O.~Christensen, M.~Hasannasab and F.~Philipp, \emph{Frame
properties of operator orbits}, Math.\ Nachr.\ \textbf{293}
(2020), 52-66.

\bibitem{DGH}
J.~Deddens, R.~Gellar and D.~Herrero, \emph{Commutants and cyclic
vectors}, Proc.\ Amer.\ Math.\ Soc.\ \textbf{43} (1974), 169-170.

\bibitem{DS}
P.~Duren and A.~Schuster, \emph{Bergman Spaces}, Mathematical
Surveys and Monographs, vol.~100, Amer.\ Math.\ Soc., Providence,
RI, 2004.

\bibitem{Duren}
P.~L.~Duren, \emph{Theory of $H^p$ Spaces}, Academic Press, New
York, 1970; reprinted by Dover, 2000.

\bibitem{Hardy}
G.~H.~Hardy, \emph{Divergent Series}, Oxford Univ.\ Press, 1949.

\bibitem{HKZ}
H.~Hedenmalm, B.~Korenblum and K.~Zhu, \emph{Theory of Bergman
Spaces}, Graduate Texts in Mathematics, vol.~199, Springer, New
York, 2000.

\bibitem{KR}
R.~V.~Kadison and J.~R.~Ringrose, \emph{Fundamentals of the Theory
of Operator Algebras, Vol.~II: Advanced Theory}, Academic Press,
1986.

\bibitem{Katznelson}
Y.~Katznelson, \emph{An Introduction to Harmonic Analysis}, 3rd
ed., Cambridge Univ.\ Press, 2004.

\bibitem{Nikolski}
N.~K.~Nikolski, \emph{Operators, Functions, and Systems: An Easy
Reading, Vol.~1: Hardy, Hankel, and Toeplitz}, Mathematical
Surveys and Monographs, vol.~92, Amer.\ Math.\ Soc., 2002.

\bibitem{PR}
V.~I.~Paulsen and M.~Raghupathi, \emph{An Introduction to the
Theory of Reproducing Kernel Hilbert Spaces}, Cambridge Studies in
Advanced Mathematics, vol.~152, Cambridge Univ.\ Press, 2016.

\bibitem{Rudin}
W.~Rudin, \emph{Real and Complex Analysis}, 3rd ed., McGraw-Hill,
1987.

\bibitem{Sarason}
D.~Sarason, \emph{Generalized interpolation in $H^\infty$},
Trans.\ Amer.\ Math.\ Soc.\ \textbf{127} (1967), 179-203.

\bibitem{SzNFBK}
B.~Sz.-Nagy, C.~Foia\c{s}, H.~Bercovici and L.~K\'erchy,
\emph{Harmonic Analysis of Operators on Hilbert Space}, 2nd ed.,
Universitext, Springer, New York, 2010.

\bibitem{Zhu}
K.~Zhu, \emph{Operator Theory in Function Spaces}, 2nd ed.,
Mathematical Surveys and Monographs, vol.~138, Amer.\ Math.\ Soc.,
2007.

\bibitem{Zygmund}
A.~Zygmund, \emph{Trigonometric Series}, Vol.~I, 3rd ed.,
Cambridge Univ.\ Press, 2002.

\end{thebibliography}
\end{document}